\documentclass[11pt,a4paper]{article}
\usepackage[utf8]{inputenc}
\usepackage[T1]{fontenc}
\usepackage{lmodern}
\usepackage{amsmath,amssymb,amsthm,mathtools}
\usepackage{booktabs}
\usepackage{enumitem}
\usepackage[margin=2.6cm]{geometry}
\usepackage{microtype}
\usepackage[hidelinks]{hyperref}
\usepackage[ngerman,english]{babel}

\newtheorem{theorem}{Theorem}
\newtheorem{lemma}[theorem]{Lemma}
\newtheorem{corollary}[theorem]{Corollary}

\theoremstyle{definition}
\newtheorem{definition}[theorem]{Definition}
\newtheorem{example}[theorem]{Example}
\theoremstyle{remark}
\newtheorem{remark}[theorem]{Remark}

\newcommand{\W}[2]{\mathrm{W}(#1\!\leftarrow\!#2)}
\newcommand{\R}[2]{\mathrm{R}(#1\!\rightarrow\!#2)}

\title{Reversing piles of two cards by adjacent transpositions:\\
values of OEIS A013927 up to $n=27$}
\author{Martin Strehler\\
\small\href{mailto:martin.strehler@whz.de}{\texttt{martin.strehler@whz.de}}}
\date{December 2026}

\begin{document}
\maketitle

\begin{abstract}
Sequence A013927 of the OEIS asks for the minimal number $a(n)$ of transpositions of
single cards in adjacent piles needed to reverse the order of $n$ piles of two cards,
$\{1,1\},\dots,\{n,n\}$; this is Winkler's puzzle \emph{Sorting pairs in bins}. We give
a short self-contained proof of Winkler's lower bound
$a(n)\ge\lceil n(2n-1)/3\rceil$, a new, time-symmetric construction attaining it for all
$n=2^m+1$ (a case first settled by Ito, Teruyama and Yoshida), and explicit,
machine-checkable optimal solutions for $9\le n\le 23$ and $n=25,27$. The bound is
attained in all these cases, which extends the known terms of A013927 from $n\le 8$ to
$n\le23$ and $n=25,27$. The smallest open case is $n=24$.
\end{abstract}

\section{Introduction}

Following the OEIS~\cite{OEIS}, we consider $2n$ cards in $n$ piles of two, namely
$\{1,1\},\{2,2\},\dots,\{n,n\}$ from left to right. A move transposes a single card of
one pile with a single card of an adjacent pile. Let $a(n)$ be the minimal number of moves
that reverse the order of the piles, i.e.\ end with $\{n,n\},\dots,\{1,1\}$.

It is convenient to name every card by its \emph{destination}: card $c$ must end in pile
$n+1-c$, and we rename it $n+1-c$. Then pile $i$ initially holds two cards named
$n+1-i$, and every card has to reach the pile carrying its name. This is the form in which
Winkler stated the puzzle as \emph{Sorting pairs in bins}~\cite{Winkler2004}; we use it
from now on.

Winkler~\cite{Winkler2004} gave the lower bound $\lceil n(2n-1)/3\rceil$. It is attained
for $n\le5$, but for $n=6$ a computer search shows that $23$ moves are
needed~\cite{West2008,ITY2012}. In 2008 the puzzle was the prize question
(\emph{Krawattenr\"atsel}) of Spektrum Akademischer Verlag and the German Mathematical
Society for the German Year of Mathematics~\cite{DMV2009,FU2009}. Ito, Teruyama and
Yoshida~\cite{ITY2012} gave a recursive algorithm using fewer than $2n^2/3$ moves which is
optimal for $n=2^m+1$; they also reported that a computer search attains the bound for all
$n\le20$ except $n=6$, and conjectured that $6$ is the only exception. The OEIS lists
$a(n)$ for $n\le8$.

Our results are:
\begin{enumerate}[nosep]
\item a short proof of the lower bound via a potential function
      (Theorem~\ref{thm:bound});
\item a new construction for $n=2^m+1$ that is invariant under time reversal combined with
      renaming $v\mapsto n+1-v$, with a complete proof (Theorem~\ref{thm:construction});
\item explicit optimal solutions for $9\le n\le23$ and $n=25,27$ (Section~\ref{sec:values}),
      giving
\[
  a(n)=\left\lceil\frac{n(2n-1)}{3}\right\rceil\qquad(2\le n\le 23,\ n\ne6;\ n=25,27).
\]
\end{enumerate}

\section{Notation and the lower bound}\label{sec:bound}

Since a pile is a set, we write it as a sorted pair $[\ell,h]$ with $\ell\le h$, its
\emph{low} and its \emph{high} card. Recall that cards are named by their destination
pile. The start position is $[n,n],[n-1,n-1],\dots,[1,1]$ and the goal is
$[1,1],[2,2],\dots,[n,n]$. A pile is \emph{homogeneous} if $\ell=h$.

A move at the boundary $i\,|\,i+1$ takes a card $x$ from pile $i$ and a card $y\ne x$
from pile $i+1$ and exchanges them. We write $z$ for the other card of pile $i$ and $w$
for the other card of pile $i+1$ (the \emph{companions}). The move is \emph{forward}
if $x>y$, i.e.\ if both moving cards approach their destination.

\begin{definition}
For a position let
\[
  \Psi \;=\; \frac12\sum_{\substack{\text{cards } u \text{ in pile } i,\ v \text{ in pile } j\\ i<j}}
  \operatorname{sgn}(u-v),
\]
the sum running over all pairs of cards in different piles. Then
$\Psi(\text{start})=\frac12\cdot4\binom n2=n(n-1)$ and $\Psi(\text{goal})=-n(n-1)$.
\end{definition}

\begin{lemma}[move balance]\label{lem:balance}
For a forward move,
\[
  \Delta\Psi \;=\; -3+\lambda(z)+\lambda(w),\qquad
  \lambda(o)=\begin{cases}
     0, & y<o<x,\\[2pt]
     \tfrac12, & o=x \text{ or } o=y,\\[2pt]
     1, & \text{otherwise.}
  \end{cases}
\]
For a backward move ($x<y$) we have $\Delta\Psi\ge 1$.
\end{lemma}

\begin{proof}
Only pairs involving $x$ or $y$ change. The pair $\{x,y\}$ contributes
$\operatorname{sgn}(x-y)$ before and $\operatorname{sgn}(y-x)$ after the move. Pairs of
$x$ or $y$ with cards outside piles $i,i+1$ do not change, because $x$ and $y$ stay
inside the block $\{i,i+1\}$. The pair $(z,y)$ (different piles) is replaced by $(z,x)$,
and $(x,w)$ by $(y,w)$. Hence
\[
  2\,\Delta\Psi = -2\operatorname{sgn}(x-y)
     + \bigl[\operatorname{sgn}(z-x)-\operatorname{sgn}(z-y)\bigr]
     + \bigl[\operatorname{sgn}(y-w)-\operatorname{sgn}(x-w)\bigr].
\]
For $x>y$ each bracket equals $-2$ if the companion lies strictly between $y$ and $x$,
$-1$ if it equals $x$ or $y$, and $0$ otherwise. For $x<y$ each bracket is $\ge0$ by
monotonicity of $\operatorname{sgn}$, so $2\Delta\Psi\ge2$.
\end{proof}

We call $3+\Delta\Psi$ the \emph{defect} of a move; a forward move of defect $0$ is
\emph{perfect}. Summing over a solution with $a$ moves gives
\begin{equation}\label{eq:balance}
  3a \;=\; 2n(n-1) + \sum_{\text{moves}}\text{defect}.
\end{equation}
Thus $3$ is the largest possible decrease of $\Psi$ per move; this is Winkler's
``point system'' argument~\cite{Winkler2004,ITY2012}, which alone gives
$a(n)\ge\lceil 2n(n-1)/3\rceil$. The improvement comes from homogeneous piles.

A move \emph{opens} a pile if the pile is homogeneous before the move, and it
\emph{closes} a pile if the pile is homogeneous afterwards. For a forward move:
\begin{itemize}[nosep]
  \item pile $i$ is opened $\iff z=x$, and closed $\iff z=y$;
  \item pile $i+1$ is opened $\iff w=y$, and closed $\iff w=x$.
\end{itemize}
By Lemma~\ref{lem:balance} each of these \emph{events} costs at least $\tfrac12$. A move
contains at most two events, and a backward move has defect at least $4$. Hence every
move satisfies
\begin{equation}\label{eq:events}
  \text{defect} \;\ge\; \tfrac12\cdot\#\{\text{events of the move}\}.
\end{equation}

\begin{theorem}[lower bound; Winkler]\label{thm:bound}
For $n\ge2$,
\[
  a(n)\;\ge\;\left\lceil\frac{n(2n-1)}{3}\right\rceil \;=\; \left\lceil\frac13\binom{2n}{2}\right\rceil.
\]
\end{theorem}

\begin{proof}
Every pile is homogeneous at the start and at the end. A pile $i\ne\frac{n+1}2$ starts with
the wrong cards, so it is changed at some time; the first move that changes it opens it.
For odd $n$ the middle pile $m=\frac{n+1}2$ already holds $\{m,m\}$, but the two cards
$n$ must travel from pile~$1$ to pile~$n$ and therefore pass through pile~$m$; so pile~$m$
is changed, hence opened, as well. After its last opening every pile is inhomogeneous and
at the end it is homogeneous, so it is closed at least once. By~\eqref{eq:events} the total
defect is at least $\frac12\cdot2n=n$, and~\eqref{eq:balance} gives $3a\ge2n(n-1)+n=n(2n-1)$.
\end{proof}

\begin{remark}
$\binom{2n}{2}$ is the number of inversions in the reversal of a list of $2n$
\emph{distinct} items: the bound behaves as if the two equal cards also had to pass each
other. For general $k$ the same argument gives $\lceil\binom{kn}{2}/(2k-1)\rceil$, the bound
quoted in~\cite{ITY2012,NST2015}.
\end{remark}

\begin{corollary}\label{cor:tight}
If $n\not\equiv1\pmod3$, a solution attains the bound if and only if every pile is opened
exactly once and closed exactly once and all other moves are perfect.
\end{corollary}

\begin{proof}
For $n\not\equiv1\pmod 3$ the number $n(2n-1)$ is divisible by $3$, so a solution with
$n(2n-1)/3$ moves has total defect exactly $n$ by~\eqref{eq:balance}; the proof of
Theorem~\ref{thm:bound} shows that this forces the stated structure.
\end{proof}

For $n\equiv1\pmod 3$ we have $3\lceil n(2n-1)/3\rceil=n(2n-1)+2$, so a solution
attaining the bound may carry an extra defect of $2$.

\section{Standard moves, waves and time reversal}\label{sec:waves}

\begin{lemma}\label{lem:standard}
A perfect move exchanges the high card of pile $i$ with the low card of pile $i+1$:
\[
  \bigl([\ell,h],[\ell',h']\bigr)\;\longmapsto\;\bigl([\ell',\ell],[h',h]\bigr),
  \qquad \ell'<\ell<h,\quad \ell'<h'<h.
\]
\end{lemma}

\begin{proof}
Perfect means $y<z<x$ and $y<w<x$, so $x=h$, $z=\ell$, $y=\ell'$, $w=h'$ with strict
inequalities.
\end{proof}

We call the move $([\ell,h],[\ell',h'])\mapsto([\ell',\ell],[h',h])$ with $h>\ell'$ a
\emph{standard move} also when equalities occur; its defect is then $\tfrac12$ for each
equality among $\ell=h$, $\ell=\ell'$, $h'=h$, $h'=\ell'$.

\begin{definition}[waves]
For $a<b$ let $\W ab$ be the sequence of standard moves at the boundaries
$b-1|b,\; b-2|b-1,\;\dots,\;a|a+1$, and $\R ab$ the sequence of standard moves at
$a|a+1,\dots,b-1|b$. A wave consists of $b-a$ moves.
\end{definition}

In the typical case, described in the next lemma, the low card of pile $b$ runs in one
sweep to pile $a$ during $\W ab$, and the high card of pile $a$ runs to pile $b$ during
$\R ab$.

\begin{lemma}[effect of a wave]\label{lem:wave}
Let $[\ell_j,h_j]$ be the piles before $\W ab$ and $y=\ell_b$, and assume
$y\le\ell_j$ for $a\le j<b$. Then $y$ is carried to pile $a$, and after the wave
\[
  B_a=\{y,\ell_a\},\qquad B_j=\{\ell_j,h_{j-1}\}\ \ (a<j<b),\qquad B_b=\{h_{b-1},h_b\},
\]
i.e.\ the high cards $h_a,\dots,h_{b-1}$ move one pile to the right. All moves of the wave
are perfect if and only if
\[
  y<\ell_j<h_j\ (a\le j<b),\qquad \ell_j<h_{j-1}\ (a<j<b),\qquad y<h_b<h_{b-1};
\]
each equality in one of these conditions costs $\tfrac12$.
\end{lemma}

\begin{proof}
When $y$ stands at the boundary $j-1|j$, pile $j-1$ is still $[\ell_{j-1},h_{j-1}]$ and
pile $j$ contains $y$ and $w_j$, where $w_j=\ell_j$ for $j<b$ and $w_b=h_b$. The standard
move sends $h_{j-1}$ to pile $j$ and $y$ to pile $j-1$. The conditions are those of
Lemma~\ref{lem:standard} for each single move.
\end{proof}

Let $\sigma$ denote the renaming $v\mapsto n+1-v$ of all cards. It exchanges the start
and the goal position.

\begin{lemma}[time reversal]\label{lem:sym}
If standard moves at the boundaries $j_1,\dots,j_r$ lead from a position $S$ to a
position $T$, then standard moves at the boundaries $j_r,\dots,j_1$ lead from $\sigma(T)$
to $\sigma(S)$, with the same defects; openings become closings and vice versa.
\end{lemma}

\begin{proof}
It suffices to consider one move $([\ell,h],[\ell',h'])\mapsto([\ell',\ell],[h',h])$ with
$\ell'\le\ell$, $h'\le h$, $\ell'<h$. Since $\sigma$ reverses the order,
$\sigma([\ell',\ell],[h',h])=([\sigma\ell,\sigma\ell'],[\sigma h,\sigma h'])$. The standard move
at the same boundary is allowed because $\sigma\ell'>\sigma h$, and it produces
$([\sigma h,\sigma\ell],[\sigma h',\sigma\ell'])=\sigma([\ell,h],[\ell',h'])$. The equalities
that determine the defect correspond to each other.
\end{proof}

Under time reversal a wave $\W ab$ becomes $\R ab$ and vice versa. Hence a solution can
be built symmetrically from a \emph{first half} $H$ leading from the start to a position
$X$ from which a single standard move leads to $\sigma(X)$:
\[
  \text{start}\xrightarrow{\;H\;}X\xrightarrow{\text{middle move}}\sigma(X)
  \xrightarrow{\;\text{$H$ reversed, as in Lemma~\ref{lem:sym}}\;}\text{goal}.
\]
If $H$ opens every pile exactly once, all other moves of $H$ are perfect, and the middle
move is perfect, then the total defect is exactly $n$, and by~\eqref{eq:balance} the
solution has $n(2n-1)/3$ moves.

\section{A time-symmetric construction for \texorpdfstring{$n=2^m+1$}{n=2\textasciicircum{}m+1}}\label{sec:construction}

Let $n=2N+1$ with $N=2^{m-1}$, $m\ge1$.

\begin{definition}[first half $H$]\label{def:H}
$H$ consists of the following waves, in this order:
\begin{enumerate}[label=(\Alph*),nosep]
  \item $\W{\lceil f/2\rceil}{f}$ for $f=2,3,\dots,n-2$;
  \item $\W1{n-1}$;
  \item \emph{clean-up} in the block of piles $2,\dots,N$:
        \begin{itemize}[nosep]
          \item $\W{2+i}{N-1-i}$ for $i=0,\dots,\frac N2-2$;
          \item then, for $M=\frac N2,\frac N4,\dots,2$ and with $u=N-M+1$:
                $\W{u+i}{N-i}$ for $i=0,\dots,\frac M2-1$;
        \end{itemize}
  \item $\W{N+1}{n}$.
\end{enumerate}
The \emph{middle move} is the standard move at the boundary $N\,|\,N+1$.
\end{definition}

In phase (A) the low card of pile $f$ runs halfway towards pile $1$. Part (C) repeatedly
halves the block it works on, with nested waves $u\leftarrow N$, $u+1\leftarrow N-1$,
\dots; this is where $N=2^{m-1}$ is needed. (For no other odd $n\le69$ does the same
recipe reach the goal.)

\begin{example}
\begin{align*}
n=9:\quad & \W12,\W23,\W24,\W35,\W36,\W47,\\ &\W18,\ \ \W23,\W34,\ \ \W59.\\[4pt]
n=17:\quad & \W12,\W23,\W24,\W35,\W36,\W47,\W48,\\
 &\W59,\W5{10},\W6{11},\W6{12},\W7{13},\W7{14},\\
 &\W8{15},\ \ \W1{16},\ \ \W27,\W36,\W45,\\ &\W58,\W67,\ \ \W78,\ \ \W9{17}.
\end{align*}
\end{example}

\begin{theorem}\label{thm:construction}
For every $m\ge1$, each wave of $H$ is executable, $H$ opens every pile exactly once and
contains only perfect moves otherwise, and the middle move is perfect and leads from the
final position $X$ of $H$ to $\sigma(X)$. Consequently
\[
  H,\ \text{middle move},\ \text{$H$ reversed (Lemma~\ref{lem:sym})}
\]
is a solution of total defect $n$, and
\[
  a(2^m+1)=\frac{n(2n-1)}{3}=\frac{(2^m+1)(2^{m+1}+1)}{3}.
\]
\end{theorem}

The value of $a(2^m+1)$ was first obtained by Ito, Teruyama and Yoshida~\cite{ITY2012}
with a different, recursive algorithm that reduces $n$ to $(n+1)/2$. The construction above is not
recursive, and its solutions are invariant under time reversal combined with~$\sigma$.

The proof consists of a description of all intermediate positions. In each step we check
the conditions of Lemma~\ref{lem:wave} and read off the result from it. We write
$B_j=[\ell_j,h_j]$ for pile $j$ before the current wave $\W ab$, with $y=\ell_b$; piles
outside $a,\dots,b$ do not change. The case $m=1$ ($n=3$) is checked directly:
$[3,3][2,2][1,1]\to[2,3][2,3][1,1]\to[2,3][1,2][1,3]=X$, and the middle move at $1|2$ gives
$[1,2][2,3][1,3]=\sigma(X)$. From now on let $m\ge2$, i.e.\ $N\ge2$.

\subsection*{Step 1: phase (A)}

\begin{lemma}\label{lem:A}
For $f\ge2$ let $T_f$ be the following position of $f$ piles holding the cards
$1,\dots,f$, with $p=\lfloor f/2\rfloor$:
\begin{align*}
  B_j&=[f+1-2j,\;f+2-2j] && (1\le j\le p),\\
  B_{p+i}&=[p+1-i,\;p+i] && (1\le i\le p), &&\text{if $f$ is even},\\
  B_{p+1}=[1,p+1],\quad B_{p+1+i}&=[p+1-i,\;p+1+i] && (1\le i\le p), &&\text{if $f$ is odd}.
\end{align*}
After the waves of (A) up to and including $f$, piles $f+1,\dots,n$ are still in the start
position, and piles $1,\dots,f$ form $T_f$ with every card increased by $n-f$. The wave for
$f=2$ has defect $1$, every further wave has defect $\tfrac12$ (opening pile $f$).
\end{lemma}

\begin{proof}
For $f=2$, $\W12$ is the single move $([n,n],[n-1,n-1])\mapsto([n-1,n],[n-1,n])$, which is
$T_2$ shifted by $n-2$ and opens both piles. For the step $f\to f+1$ we compute relative to
$T_f$: the two cards of pile $f+1$ then have relative value $0$, and at the end everything
is increased by $1$. We have $y=0$ and $B_{f+1}=[0,0]$, so $h_b=y$, which is the unavoidable
defect $\tfrac12$. All other conditions are strict:

\emph{$f=2p$ even}, wave $\W{p+1}{2p+1}$. Piles $p+i$ ($1\le i\le p$) are $[p+1-i,p+i]$, so
$0<\ell<h$; further $\ell_{p+i}=p+1-i<p+i-1=h_{p+i-1}$ for $i\ge2$, and $0<h_{2p}=2p$.
Lemma~\ref{lem:wave} yields $B_{p+1}=[0,p]$, $B_{p+i}=[p+1-i,\,p+i-1]$ $(2\le i\le p)$,
$B_{2p+1}=[0,2p]$. After adding $1$ this is the odd case of $T_{2p+1}$; piles $1,\dots,p$
fit as well, since $[f+1-2j,f+2-2j]+1=[(f+1)+1-2j,(f+1)+2-2j]$.

\emph{$f=2p+1$ odd}, wave $\W{p+1}{2p+2}$. Here $B_{p+1}=[1,p+1]$ and
$B_{p+1+i}=[p+1-i,p+1+i]$, all with $0<\ell<h$ (for pile $p+1$ since $p\ge1$). We have
$\ell_{p+2}=p<p+1=h_{p+1}$, $\ell_{p+1+i}=p+1-i<p+i=h_{p+i}$ $(i\ge2)$ and $0<h_{2p+1}$. The
result is $B_{p+1}=[0,1]$, $B_{p+1+i}=[p+1-i,\,p+i]$ $(1\le i\le p)$, $B_{2p+2}=[0,2p+1]$;
after adding $1$ this is $T_{2p+2}$.
\end{proof}

At the end of (A) we have $f=n-2=2N-1$, $p=N-1$ and shift $2$, so the position is
\[
  [2N+2-2j,\;2N+3-2j]_{\,1\le j\le N-1},\quad [3,N+2],\quad [N+2-i,\;N+2+i]_{\,1\le i\le N-1},
  \quad [2,2],\quad [1,1].
\]

\subsection*{Step 2: wave (B)}

For $\W1{2N}$ we have $y=2$ and $B_{2N}=[2,2]$, giving defect $\tfrac12$. All piles
$1,\dots,2N-1$ have low card $\ge3$, and pile $N$ satisfies $3<N+2$. The condition
$\ell_j<h_{j-1}$ holds: $2N+2-2j<2N+5-2j$ for $2\le j\le N-1$, $3<5$ for $j=N$, $N+1<N+2$
for $j=N+1$, and $N+2-i<N+1+i$ for $j=N+i$, $i\ge2$. Finally $2<2N+1=h_{2N-1}$.
Lemma~\ref{lem:wave} gives the position
\[
  U:\quad \begin{aligned}[t]
  &[2,2N],\ \ [2N+2-2j,\;2N+5-2j]_{\,2\le j\le N-1},\ \ [3,5],\\
  &[N+1,N+2],\ \ [N+1-i,\;N+2+i]_{\,1\le i\le N-1},\ \ [1,1].
  \end{aligned}
\]

\subsection*{Step 3: first clean-up stage}

\begin{lemma}\label{lem:C1}
For $0\le w\le \frac N2-1$ let $J_w$ be the position of piles $1,\dots,N$ given by
\begin{align*}
  B_j&=[2j,\;2N+2-2j] && (1\le j\le w+1),\\
  B_j&=[2N+2-2j,\;2N+5-2j+2w] && (w+2\le j\le N-1-w),\\
  B_{N-r}&=[4r+3,\;4r+5] && (0\le r\le w).
\end{align*}
Then $J_0=U|_{1..N}$, and the wave $\W{w+2}{N-1-w}$ leads perfectly from $J_w$ to
$J_{w+1}$.
\end{lemma}

\begin{proof}
$J_0$ agrees with $U$. Let $a=w+2$ and $b=N-1-w$; since $w\le\frac N2-2$ we have $a<b$.
Piles $a,\dots,b$ belong to the middle range and $y=\ell_b=2w+4$. For $a\le j<b$ we have
$y<2N+2-2j=\ell_j$ (equivalent to $j<b$), $\ell_j<h_j$ (difference $3+2w$) and
$\ell_j<h_{j-1}=2N+7-2j+2w$. Finally $y<h_b=4w+7<h_{b-1}=4w+9$. Everything is strict, and
Lemma~\ref{lem:wave} gives $B_a=[2w+4,\,2N-2w-2]=[2a,2N+2-2a]$,
$B_j=[2N+2-2j,\,2N+7-2j+2w]$ for $a<j<b$, and $B_b=[4w+7,4w+9]$ with $b=N-(w+1)$. This is
$J_{w+1}$.
\end{proof}

\subsection*{Step 4: the halving stages}

For $M\in\{\frac N2,\frac N4,\dots,1\}$ put $s=2N/M$, $g=N/M=\frac s2$ and
$H_t=2N+1-s(t-1)$. Let $I_M$ be the statement: piles $1,\dots,N-M$ contain
$\sigma$-pairs $\{k,2N+2-k\}$, and for $1\le t\le M$
\[
  B_{N-M+t}=[H_t-g,\;H_t].
\]

\begin{lemma}\label{lem:CM}
(a) After the first clean-up stage, $I_{N/2}$ holds.
(b) If $I_M$ holds with $M\ge2$, then the waves $\W{N-M+1+i}{N-i}$, $i=0,\dots,\frac M2-1$,
are perfect, and afterwards $I_{M/2}$ holds.
\end{lemma}

\begin{proof}
(a) In $J_{N/2-1}$ the middle range is empty. Piles $1,\dots,\frac N2$ are
$[2j,2N+2-2j]$, i.e.\ $\sigma$-pairs. For $M=\frac N2$ we have $s=4$, $g=2$; pile $N-r$ has
$t=\frac N2-r$ and $H_t=4r+5$, so $[H_t-g,H_t]=[4r+3,4r+5]$ as in $J_{N/2-1}$.

(b) Index the piles of the block by $t=1,\dots,M$ and use $sM=2N$. We claim that after
$i'$ waves ($0\le i'\le\frac M2$)
\begin{align*}
  B_t&=[H_{M+1-t}-g,\;H_t-g] && (1\le t\le i'),\\
  B_t&=[H_t-g,\;H_t+i's] && (i'<t\le M-i'),\\
  B_t&=[1+(2r-1)s,\;1+2rs],\ \ r=M+1-t && (M-i'<t\le M).
\end{align*}
For $i'=0$ this is $I_M$. The next wave has $a=i'+1<b=M-i'$, hence $y=\ell_b=H_b-g$. Since
$H$ is strictly decreasing, for $a\le t<b$ we get $y<H_t-g=\ell_t<h_t$ and
$\ell_t<H_{t-1}+i's=h_{t-1}$; moreover $y<H_b+i's=h_b<h_{b-1}$. So the wave is perfect.
It produces $B_a=[H_b-g,H_a-g]$ with $b=M+1-a$, the middle piles $[H_t-g,H_t+(i'+1)s]$, and
$B_b=[H_b+i's,H_b+(i'+1)s]$. Since $H_b=1+(i'+1)s$ this is the end range for $r=i'+1$, which
proves the claim for $i'+1$.

At the end, piles $t\le M/2$ hold $\sigma$-pairs, because
$H_{M+1-t}+H_t-2g=4N+2-s(M-1)-s=2N+2$. For piles $t>M/2$ put $t'=t-\frac M2$; with
$M'=\frac M2$, $s'=2s$, $g'=s$ and $r=M'+1-t'$,
\[
  1+2rs=1+s'(M'+1-t')=2N+1-s'(t'-1)=H'_{t'},\qquad 1+(2r-1)s=H'_{t'}-g'.
\]
This is $I_{M/2}$.
\end{proof}

After the last stage ($M=2$), $I_1$ holds: piles $1,\dots,N-1$ hold $\sigma$-pairs and
$B_N=[H_1-N,H_1]=[N+1,2N+1]$. Piles $N+1,\dots,2N+1$ were not touched by (C).

\subsection*{Step 5: wave (D) and the middle move}

For $\W{N+1}{2N+1}$ we have $y=1$ and $B_{2N+1}=[1,1]$, giving defect $\tfrac12$. Piles
$N+1,\dots,2N$ are $[N+1,N+2]$ and $[N+1-i,N+2+i]$, all with $1<\ell<h$; further
$\ell_{N+2}=N<N+2=h_{N+1}$, $\ell_{N+1+i}=N+1-i<N+1+i=h_{N+i}$ $(i\ge2)$ and
$1<2N+1=h_{2N}$. The result is $B_{N+1}=[1,N+1]$, $B_{N+2}=[N,N+2]$,
$B_{N+1+i}=[N+1-i,N+1+i]$ and $B_{2N+1}=[1,2N+1]$. This is $X$: apart from $B_N=[N+1,n]$
and $B_{N+1}=[1,N+1]$ every pile holds a $\sigma$-pair, and $\sigma$ exchanges exactly the
contents of $B_N$ and $B_{N+1}$.

The middle move $([N+1,n],[1,N+1])\mapsto([1,N+1],[N+1,n])$ exchanges $x=n$ and $y=1$. Both
companions equal $N+1$ and lie strictly between $1$ and $n$; the move is perfect, and the
result is $\sigma(X)$.

\subsection*{Step 6: conclusion}

The defect of $H$ is $1+\tfrac12(n-4)$ in (A), $\tfrac12$ in (B), $0$ in (C) and $\tfrac12$ in
(D), in total $\frac n2$; every pile is opened exactly once (piles $1,\dots,n-2$ in (A),
pile $n-1$ in (B), pile $n$ in (D)). By Lemma~\ref{lem:sym} the reversed second half has
the same defect $\frac n2$. With the perfect middle move the total defect is $n$,
and~\eqref{eq:balance} gives $3a=2n(n-1)+n$. By Theorem~\ref{thm:bound} this is optimal.
\qed

\begin{remark}
The power of two enters only in Step~4: the halving $M\to M/2$ must arrive at $M=1$ with
integral $s=2N/M$ and $g=N/M$. 
\end{remark}

\section{Values and explicit solutions}\label{sec:values}

\begin{center}\small
\setlength{\tabcolsep}{3.5pt}
\begin{tabular}{r*{13}{c}}
\toprule
$n$ & 1&2&3&4&5&6&7&8&9&10&11&12&13\\ \midrule
$a(n)$ & 0&2&5&10&15&\textbf{23}&31&40&51&64&77&92&109\\ \midrule
$n$ & 14&15&16&17&18&19&20&21&22&23&24&25&26\\ \midrule
$a(n)$ & 126&145&166&187&210&235&260&287&316&345&?&409&?\\ \bottomrule
\end{tabular}
\end{center}

\noindent
For $n\ne6$ every listed value equals the lower bound of Theorem~\ref{thm:bound}, and
$a(27)=477$ as well. For $n=24$ and $n=26$ the bound is $376$ and $442$; we have not found
solutions of that length. The values $a(n)$ for $n\le8$ are those of the
OEIS~\cite{OEIS}; $a(9)=51$ and $a(17)=187$ also follow from Theorem~\ref{thm:construction}
and from~\cite{ITY2012}.

The solutions below were found by a depth-first search whose steps are whole waves; they
are given as wave lists in the notation of Section~\ref{sec:waves} (each wave is a
sequence of standard moves at consecutive boundaries). Every list was checked by an
independent program that simulates the moves in the original OEIS labelling, confirms
that the goal is reached and counts the moves. The lists and the program are available as
ancillary files (\texttt{solutions.json}, \texttt{verify.py}) on the author's website\footnote{\url{https://www.whz.de/pti/organisation/fachgruppe-mathematik/personen/martin-strehler/reversing-card-piles/}}. For example, the solution
for $n=9$ starts with $\W19$: the moves at the boundaries $8|9,7|8,\dots,1|2$, each
exchanging the high card of the left pile with the low card of the right pile.

\medskip
{\small
\begin{description}[leftmargin=3.2em,style=sameline,font=\normalfont]
\item[$n=9$:] 51 moves, 11 waves.\\
$\W{1}{9},\allowbreak\ \W{1}{9},\allowbreak\ \W{2}{8},\allowbreak\ \W{2}{9},\allowbreak\ \R{5}{9},\allowbreak\ \R{4}{9},\allowbreak\ \W{3}{5},\allowbreak\ \W{3}{7},\allowbreak\ \W{4}{6},\allowbreak\ \W{5}{8},\allowbreak\ \W{6}{8}$.
\item[$n=10$:] 64 moves, 13 waves.\\
$\W{1}{10},\allowbreak\ \W{1}{10},\allowbreak\ \W{2}{10},\allowbreak\ \W{2}{10},\allowbreak\ \W{3}{8},\allowbreak\ \R{6}{10},\allowbreak\ \W{4}{6},\allowbreak\ \W{3}{8},\allowbreak\ \W{4}{9},\allowbreak\ \W{7}{9},\allowbreak\ \W{8}{10},\allowbreak\ \R{5}{8},\allowbreak\ \W{5}{7}$.
\item[$n=11$:] 77 moves, 13 waves.\\
$\W{1}{11},\allowbreak\ \W{1}{11},\allowbreak\ \W{2}{10},\allowbreak\ \R{4}{11},\allowbreak\ \W{2}{10},\allowbreak\ \W{3}{8},\allowbreak\ \R{5}{11},\allowbreak\ \R{7}{10},\allowbreak\ \W{3}{9},\allowbreak\ \R{5}{10},\allowbreak\ \R{4}{9},\allowbreak\ \R{4}{6},\allowbreak\ \W{6}{8}$.
\item[$n=12$:] 92 moves, 16 waves.\\
$\R{1}{12},\allowbreak\ \R{1}{12},\allowbreak\ \W{1}{10},\allowbreak\ \W{1}{11},\allowbreak\ \W{2}{9},\allowbreak\ \W{3}{8},\allowbreak\ \W{4}{7},\allowbreak\ \W{2}{11},\allowbreak\ \R{8}{11},\allowbreak\ \R{7}{11},\allowbreak\ \W{3}{8},\allowbreak\ \W{4}{9},\allowbreak\ \W{8}{10},\allowbreak\ \R{5}{8},\allowbreak\ \W{5}{7},\allowbreak\ \W{7}{10}$.
\item[$n=13$:] 109 moves, 19 waves.\\
$\W{1}{13},\allowbreak\ \W{1}{13},\allowbreak\ \R{2}{13},\allowbreak\ \R{2}{13},\allowbreak\ \W{2}{10},\allowbreak\ \R{5}{12},\allowbreak\ \R{6}{11},\allowbreak\ \R{4}{12},\allowbreak\ \R{3}{6},\allowbreak\ \W{2}{8},\allowbreak\ \W{6}{9},\allowbreak\ \R{8}{11},\allowbreak\ \W{3}{5},\allowbreak\ \W{3}{6},\allowbreak\ \W{8}{10},\allowbreak\ \R{5}{10},\allowbreak\ \W{4}{7},\allowbreak\ \W{5}{8},\allowbreak\ \W{7}{9}$.
\item[$n=14$:] 126 moves, 22 waves.\\
$\W{1}{14},\allowbreak\ \W{1}{14},\allowbreak\ \W{2}{13},\allowbreak\ \W{2}{14},\allowbreak\ \W{3}{12},\allowbreak\ \W{3}{14},\allowbreak\ \R{7}{14},\allowbreak\ \R{8}{13},\allowbreak\ \R{6}{14},\allowbreak\ \W{9}{10},\allowbreak\ \W{4}{8},\allowbreak\ \R{6}{9},\allowbreak\ \W{9}{11},\allowbreak\ \R{10}{13},\allowbreak\ \W{10}{12},\allowbreak\ \R{7}{9},\allowbreak\ \R{5}{12},\allowbreak\ \W{4}{6},\allowbreak\ \W{5}{7},\allowbreak\ \R{6}{11},\allowbreak\ \R{7}{10},\allowbreak\ \W{6}{7}$.
\item[$n=15$:] 145 moves, 22 waves.\\
$\R{1}{15},\allowbreak\ \R{1}{15},\allowbreak\ \R{2}{14},\allowbreak\ \R{1}{14},\allowbreak\ \W{1}{11},\allowbreak\ \W{1}{12},\allowbreak\ \W{2}{10},\allowbreak\ \R{6}{13},\allowbreak\ \R{7}{12},\allowbreak\ \W{3}{6},\allowbreak\ \W{3}{7},\allowbreak\ \W{4}{7},\allowbreak\ \R{8}{11},\allowbreak\ \R{7}{13},\allowbreak\ \R{7}{12},\allowbreak\ \R{6}{11},\allowbreak\ \W{8}{10},\allowbreak\ \R{5}{9},\allowbreak\ \W{2}{6},\allowbreak\ \W{3}{7},\allowbreak\ \R{6}{8},\allowbreak\ \R{4}{10}$.
\item[$n=16$:] 166 moves, 25 waves.\\
$\R{1}{16},\allowbreak\ \R{1}{16},\allowbreak\ \R{1}{15},\allowbreak\ \R{1}{15},\allowbreak\ \W{1}{12},\allowbreak\ \W{1}{13},\allowbreak\ \W{2}{11},\allowbreak\ \R{6}{14},\allowbreak\ \R{5}{14},\allowbreak\ \R{7}{13},\allowbreak\ \W{3}{7},\allowbreak\ \W{8}{11},\allowbreak\ \W{9}{10},\allowbreak\ \R{5}{9},\allowbreak\ \W{2}{7},\allowbreak\ \W{7}{12},\allowbreak\ \R{5}{9},\allowbreak\ \R{4}{8},\allowbreak\ \R{4}{7},\allowbreak\ \R{3}{6},\allowbreak\ \R{10}{13},\allowbreak\ \W{6}{12},\allowbreak\ \W{7}{11},\allowbreak\ \R{8}{10},\allowbreak\ \W{10}{12}$.
\item[$n=17$:] 187 moves, 40 waves.\\
$\R{1}{4},\allowbreak\ \W{2}{3},\allowbreak\ \W{3}{5},\allowbreak\ \W{3}{6},\allowbreak\ \W{4}{7},\allowbreak\ \W{4}{8},\allowbreak\ \W{5}{9},\allowbreak\ \W{5}{10},\allowbreak\ \W{6}{11},\allowbreak\ \W{6}{12},\allowbreak\ \W{7}{13},\allowbreak\ \W{7}{14},\allowbreak\ \W{8}{15},\allowbreak\ \W{1}{16},\allowbreak\ \W{2}{7},\allowbreak\ \W{3}{6},\allowbreak\ \W{4}{5},\allowbreak\ \W{5}{8},\allowbreak\ \R{6}{8},\allowbreak\ \W{8}{17},\allowbreak\ \R{9}{17},\allowbreak\ \W{5}{8},\allowbreak\ \R{6}{8},\allowbreak\ \W{3}{5},\allowbreak\ \R{4}{6},\allowbreak\ \R{2}{7},\allowbreak\ \R{1}{16},\allowbreak\ \R{8}{15},\allowbreak\ \R{7}{14},\allowbreak\ \R{7}{13},\allowbreak\ \R{6}{12},\allowbreak\ \R{6}{11},\allowbreak\ \R{5}{10},\allowbreak\ \R{5}{9},\allowbreak\ \R{4}{8},\allowbreak\ \R{4}{7},\allowbreak\ \R{3}{6},\allowbreak\ \R{3}{5},\allowbreak\ \R{2}{4},\allowbreak\ \W{1}{3}$.
\item[$n=18$:] 210 moves, 30 waves.\\
$\R{1}{18},\allowbreak\ \R{1}{18},\allowbreak\ \R{2}{17},\allowbreak\ \R{1}{17},\allowbreak\ \R{3}{16},\allowbreak\ \R{1}{16},\allowbreak\ \W{1}{12},\allowbreak\ \W{1}{13},\allowbreak\ \W{2}{11},\allowbreak\ \W{2}{14},\allowbreak\ \R{8}{15},\allowbreak\ \W{10}{11},\allowbreak\ \W{11}{12},\allowbreak\ \R{7}{8},\allowbreak\ \R{13}{14},\allowbreak\ \R{12}{13},\allowbreak\ \R{6}{15},\allowbreak\ \R{9}{14},\allowbreak\ \R{5}{14},\allowbreak\ \R{4}{7},\allowbreak\ \W{3}{6},\allowbreak\ \W{3}{9},\allowbreak\ \W{6}{7},\allowbreak\ \W{7}{10},\allowbreak\ \W{4}{12},\allowbreak\ \R{6}{9},\allowbreak\ \R{5}{8},\allowbreak\ \W{8}{11},\allowbreak\ \R{11}{13},\allowbreak\ \W{9}{12}$.
\item[$n=19$:] 235 moves, 31 waves.\\
$\R{1}{19},\allowbreak\ \R{1}{19},\allowbreak\ \R{1}{18},\allowbreak\ \R{1}{18},\allowbreak\ \W{1}{15},\allowbreak\ \W{1}{16},\allowbreak\ \W{2}{14},\allowbreak\ \W{2}{17},\allowbreak\ \W{3}{13},\allowbreak\ \R{8}{17},\allowbreak\ \R{7}{17},\allowbreak\ \R{9}{16},\allowbreak\ \R{10}{15},\allowbreak\ \R{11}{14},\allowbreak\ \W{10}{11},\allowbreak\ \R{8}{9},\allowbreak\ \R{6}{16},\allowbreak\ \W{4}{7},\allowbreak\ \W{5}{8},\allowbreak\ \R{7}{15},\allowbreak\ \R{6}{14},\allowbreak\ \W{3}{9},\allowbreak\ \W{4}{7},\allowbreak\ \W{5}{8},\allowbreak\ \W{6}{10},\allowbreak\ \W{11}{13},\allowbreak\ \R{8}{12},\allowbreak\ \W{7}{10},\allowbreak\ \W{8}{9},\allowbreak\ \W{9}{11},\allowbreak\ \R{10}{13}$.
\item[$n=20$:] 260 moves, 35 waves.\\
$\W{1}{20},\allowbreak\ \W{1}{20},\allowbreak\ \W{2}{19},\allowbreak\ \W{2}{20},\allowbreak\ \W{3}{18},\allowbreak\ \W{3}{20},\allowbreak\ \W{4}{17},\allowbreak\ \W{4}{19},\allowbreak\ \W{5}{16},\allowbreak\ \R{10}{20},\allowbreak\ \R{9}{20},\allowbreak\ \W{5}{18},\allowbreak\ \W{14}{15},\allowbreak\ \R{12}{14},\allowbreak\ \W{13}{16},\allowbreak\ \W{14}{19},\allowbreak\ \R{16}{19},\allowbreak\ \R{10}{12},\allowbreak\ \R{9}{14},\allowbreak\ \R{8}{13},\allowbreak\ \W{6}{9},\allowbreak\ \W{7}{10},\allowbreak\ \W{13}{16},\allowbreak\ \R{9}{13},\allowbreak\ \W{6}{11},\allowbreak\ \R{15}{19},\allowbreak\ \W{13}{17},\allowbreak\ \W{7}{10},\allowbreak\ \W{8}{12},\allowbreak\ \W{9}{13},\allowbreak\ \W{10}{13},\allowbreak\ \W{11}{16},\allowbreak\ \W{12}{18},\allowbreak\ \W{15}{18},\allowbreak\ \R{13}{15}$.
\item[$n=21$:] 287 moves, 40 waves.\\
$\W{1}{21},\allowbreak\ \W{1}{21},\allowbreak\ \W{2}{20},\allowbreak\ \W{2}{21},\allowbreak\ \W{3}{19},\allowbreak\ \W{3}{21},\allowbreak\ \W{4}{18},\allowbreak\ \W{4}{20},\allowbreak\ \W{5}{17},\allowbreak\ \W{5}{21},\allowbreak\ \R{11}{21},\allowbreak\ \R{12}{20},\allowbreak\ \R{11}{12},\allowbreak\ \R{10}{21},\allowbreak\ \W{14}{15},\allowbreak\ \R{9}{14},\allowbreak\ \R{8}{12},\allowbreak\ \R{10}{11},\allowbreak\ \R{9}{10},\allowbreak\ \R{7}{11},\allowbreak\ \W{10}{16},\allowbreak\ \R{15}{20},\allowbreak\ \W{11}{17},\allowbreak\ \W{12}{16},\allowbreak\ \R{16}{19},\allowbreak\ \W{14}{18},\allowbreak\ \R{16}{19},\allowbreak\ \R{15}{18},\allowbreak\ \W{6}{8},\allowbreak\ \W{7}{9},\allowbreak\ \W{8}{10},\allowbreak\ \W{6}{11},\allowbreak\ \W{9}{12},\allowbreak\ \R{11}{17},\allowbreak\ \W{10}{13},\allowbreak\ \R{7}{10},\allowbreak\ \W{10}{12},\allowbreak\ \W{11}{14},\allowbreak\ \W{12}{16},\allowbreak\ \R{13}{16}$.
\item[$n=22$:] 316 moves, 36 waves.\\
$\W{1}{22},\allowbreak\ \W{1}{22},\allowbreak\ \W{2}{22},\allowbreak\ \W{2}{22},\allowbreak\ \W{3}{20},\allowbreak\ \W{3}{21},\allowbreak\ \W{4}{19},\allowbreak\ \W{4}{22},\allowbreak\ \W{5}{18},\allowbreak\ \W{5}{22},\allowbreak\ \W{6}{17},\allowbreak\ \R{12}{22},\allowbreak\ \R{11}{22},\allowbreak\ \R{13}{21},\allowbreak\ \R{14}{20},\allowbreak\ \R{15}{19},\allowbreak\ \R{11}{13},\allowbreak\ \R{10}{13},\allowbreak\ \R{9}{12},\allowbreak\ \W{12}{15},\allowbreak\ \R{14}{21},\allowbreak\ \R{13}{20},\allowbreak\ \R{8}{19},\allowbreak\ \R{8}{11},\allowbreak\ \R{7}{15},\allowbreak\ \W{6}{12},\allowbreak\ \W{10}{13},\allowbreak\ \W{11}{14},\allowbreak\ \R{8}{11},\allowbreak\ \W{15}{17},\allowbreak\ \W{14}{18},\allowbreak\ \R{7}{16},\allowbreak\ \W{11}{13},\allowbreak\ \W{12}{14},\allowbreak\ \W{16}{18},\allowbreak\ \R{13}{16}$.
\item[$n=23$:] 345 moves, 37 waves.\\
$\W{1}{23},\allowbreak\ \W{1}{23},\allowbreak\ \W{2}{22},\allowbreak\ \W{2}{23},\allowbreak\ \W{3}{21},\allowbreak\ \W{3}{23},\allowbreak\ \W{4}{20},\allowbreak\ \W{4}{22},\allowbreak\ \W{5}{19},\allowbreak\ \W{5}{23},\allowbreak\ \W{6}{18},\allowbreak\ \R{12}{23},\allowbreak\ \R{11}{23},\allowbreak\ \R{13}{22},\allowbreak\ \R{10}{22},\allowbreak\ \R{14}{21},\allowbreak\ \W{7}{13},\allowbreak\ \R{15}{20},\allowbreak\ \W{8}{12},\allowbreak\ \W{9}{13},\allowbreak\ \R{16}{19},\allowbreak\ \R{14}{16},\allowbreak\ \W{6}{15},\allowbreak\ \R{13}{21},\allowbreak\ \R{12}{20},\allowbreak\ \R{11}{19},\allowbreak\ \W{7}{11},\allowbreak\ \W{8}{13},\allowbreak\ \R{10}{15},\allowbreak\ \W{9}{13},\allowbreak\ \W{15}{18},\allowbreak\ \W{12}{14},\allowbreak\ \W{13}{15},\allowbreak\ \R{10}{13},\allowbreak\ \W{13}{15},\allowbreak\ \W{14}{17},\allowbreak\ \R{15}{18}$.
\item[$n=25$:] 409 moves, 44 waves.\\
$\R{1}{25},\allowbreak\ \W{1}{25},\allowbreak\ \R{2}{25},\allowbreak\ \W{1}{23},\allowbreak\ \R{4}{24},\allowbreak\ \R{2}{24},\allowbreak\ \R{5}{23},\allowbreak\ \R{3}{23},\allowbreak\ \R{6}{22},\allowbreak\ \R{2}{22},\allowbreak\ \W{2}{16},\allowbreak\ \W{2}{18},\allowbreak\ \W{3}{15},\allowbreak\ \W{3}{19},\allowbreak\ \R{11}{21},\allowbreak\ \W{4}{13},\allowbreak\ \W{5}{12},\allowbreak\ \R{13}{20},\allowbreak\ \R{14}{19},\allowbreak\ \W{6}{11},\allowbreak\ \W{13}{14},\allowbreak\ \W{7}{12},\allowbreak\ \W{14}{15},\allowbreak\ \W{4}{13},\allowbreak\ \W{15}{16},\allowbreak\ \W{11}{14},\allowbreak\ \W{5}{17},\allowbreak\ \W{6}{18},\allowbreak\ \W{11}{15},\allowbreak\ \R{8}{11},\allowbreak\ \W{15}{17},\allowbreak\ \W{15}{18},\allowbreak\ \W{16}{19},\allowbreak\ \R{13}{16},\allowbreak\ \R{18}{21},\allowbreak\ \W{16}{20},\allowbreak\ \W{17}{19},\allowbreak\ \R{14}{17},\allowbreak\ \R{12}{16},\allowbreak\ \W{7}{14},\allowbreak\ \R{8}{11},\allowbreak\ \W{8}{15},\allowbreak\ \R{12}{15},\allowbreak\ \W{11}{12}$.
\item[$n=27$:] 477 moves, 100 waves.\\
$\R{1}{4},\allowbreak\ \W{2}{3},\allowbreak\ \W{3}{5},\allowbreak\ \W{3}{6},\allowbreak\ \W{4}{7},\allowbreak\ \W{4}{8},\allowbreak\ \W{5}{9},\allowbreak\ \W{5}{10},\allowbreak\ \W{6}{11},\allowbreak\ \W{6}{12},\allowbreak\ \W{7}{13},\allowbreak\ \W{7}{14},\allowbreak\ \W{8}{15},\allowbreak\ \W{8}{16},\allowbreak\ \W{9}{17},\allowbreak\ \W{9}{18},\allowbreak\ \W{10}{19},\allowbreak\ \W{10}{20},\allowbreak\ \W{11}{21},\allowbreak\ \W{11}{22},\allowbreak\ \W{12}{23},\allowbreak\ \W{12}{24},\allowbreak\ \W{13}{25},\allowbreak\ \W{1}{26},\allowbreak\ \W{14}{27},\allowbreak\ \R{2}{27},\allowbreak\ \W{5}{6},\allowbreak\ \W{11}{13},\allowbreak\ \W{9}{10},\allowbreak\ \W{6}{7},\allowbreak\ \W{2}{4},\allowbreak\ \W{7}{8},\allowbreak\ \W{10}{11},\allowbreak\ \R{8}{10},\allowbreak\ \W{4}{5},\allowbreak\ \R{10}{12},\allowbreak\ \W{5}{9},\allowbreak\ \W{6}{7},\allowbreak\ \W{2}{5},\allowbreak\ \W{7}{8},\allowbreak\ \R{5}{7},\allowbreak\ \R{8}{12},\allowbreak\ \W{4}{5},\allowbreak\ \W{12}{13},\allowbreak\ \W{5}{6},\allowbreak\ \W{1}{2},\allowbreak\ \R{7}{10},\allowbreak\ \W{6}{8},\allowbreak\ \W{8}{9},\allowbreak\ \W{10}{11},\allowbreak\ \W{7}{8},\allowbreak\ \W{11}{12},\allowbreak\ \R{5}{7},\allowbreak\ \W{8}{9},\allowbreak\ \W{4}{5},\allowbreak\ \W{9}{10},\allowbreak\ \R{3}{5},\allowbreak\ \W{9}{11},\allowbreak\ \W{5}{6},\allowbreak\ \W{8}{9},\allowbreak\ \R{2}{5},\allowbreak\ \W{2}{4},\allowbreak\ \R{5}{10},\allowbreak\ \W{6}{7},\allowbreak\ \R{10}{12},\allowbreak\ \W{5}{6},\allowbreak\ \R{7}{10},\allowbreak\ \W{4}{5},\allowbreak\ \W{11}{13},\allowbreak\ \W{3}{4},\allowbreak\ \W{10}{11},\allowbreak\ \W{4}{6},\allowbreak\ \W{5}{7},\allowbreak\ \R{7}{10},\allowbreak\ \R{6}{9},\allowbreak\ \W{4}{8},\allowbreak\ \R{13}{26},\allowbreak\ \R{13}{25},\allowbreak\ \R{12}{24},\allowbreak\ \R{12}{23},\allowbreak\ \R{11}{22},\allowbreak\ \R{11}{21},\allowbreak\ \R{10}{20},\allowbreak\ \R{10}{19},\allowbreak\ \R{9}{18},\allowbreak\ \R{9}{17},\allowbreak\ \R{8}{16},\allowbreak\ \R{8}{15},\allowbreak\ \R{7}{14},\allowbreak\ \R{7}{13},\allowbreak\ \R{6}{12},\allowbreak\ \R{6}{11},\allowbreak\ \R{5}{10},\allowbreak\ \R{5}{9},\allowbreak\ \R{4}{8},\allowbreak\ \R{4}{7},\allowbreak\ \R{3}{6},\allowbreak\ \R{3}{5},\allowbreak\ \R{2}{4},\allowbreak\ \W{1}{3}$.
\end{description}

}

\end{document}